\documentclass[12pt,reqno]{article}
﻿
\usepackage[usenames]{color}
\usepackage[colorlinks=true,
linkcolor=webgreen, filecolor=webbrown,
citecolor=webgreen]{hyperref}
﻿
\definecolor{webgreen}{rgb}{0,.5,0}
\definecolor{webbrown}{rgb}{.6,0,0}
﻿
﻿\usepackage{amsmath}
\usepackage{amssymb}
\usepackage{mathtools}
\usepackage{graphicx}
\usepackage{amscd}
\usepackage{lscape}
\usepackage{tikz}
\usepackage{tikz-cd}
\usepackage{pgfplots}
﻿
\usetikzlibrary{matrix}
\usetikzlibrary{fit,shapes}
\usetikzlibrary{positioning, calc}
\tikzset{circle node/.style = {circle,inner sep=1pt,draw, fill=white},
        X node/.style = {fill=white, inner sep=1pt},
        dot node/.style = {circle, draw, inner sep=5pt}
        }
\usepackage{tkz-fct}
﻿
\usepackage{amsthm}
\newtheorem{theorem}{Theorem}
\newtheorem{lemma}[theorem]{Lemma}
\newtheorem{proposition}[theorem]{Proposition}

﻿
\theoremstyle{definition}

\newtheorem{example}[theorem]{Example}

﻿
\usepackage{float}
﻿
\usepackage{amsmath}
\usepackage{amsfonts}
\usepackage{latexsym}
\usepackage{epsf}
﻿
﻿
\DeclareMathOperator{\Rev}{Rev}
\DeclareMathOperator{\Res}{Res}

﻿
﻿
\newcommand{\seqnum}[1]{\href{http://oeis.org/#1}{\underline{#1}}}

﻿
﻿
\begin{document}
﻿
﻿
\begin{center}
\vskip 1cm{\LARGE\bf On the vertical and horizontal halves of a Sprugnoli array} \vskip 1cm \large
Paul Barry\\
School of Science\\
South East Technological University\\
Ireland\\
\href{mailto:pbarry@wit.ie}{\tt pbarry@wit.ie}
\end{center}
\vskip .2 in
﻿
﻿
﻿
\begin{abstract} We show that the vertical half of a Sprugnoli array is again a Sprugnoli array, and we show that the horizontal half of Sprugnoli array is a Riordan array. Having introduced the Riordan and the Sprugnoli groups of lower-triangular matrices, we use Lagrange inversion and the diagonal method to prove these results.  We indicate how the study of the vertical and horizontal halves of suitable matrices can lead to special sequence discovery. We furthermore show that the vertical, and the horizontal $p$-th arrays, of a Sprugnoli array alternate between being Sprugnoli and Riordan arrays, respectively Riordan and Sprugnoli. This is illustrated by suitable examples.
\end{abstract}
﻿
\section{Introduction} This note is concerned with Riordan arrays \cite{book2, SGWW} and Sprugnoli arrays \cite{new}. If the lower-triangular matrix $M=(m_{n,k})$ is of either type, then we call the matrix  $(m_{2n-k,n})$ the \emph{vertical half} of $M$, and we call the matrix $(m_{2n,n+k})$ the \emph{horizontal half}. It is known that if $M$ is a Riordan array, then the vertical half and the horizontal half are both Riordan arrays \cite{halfr,Bri, He,Yang1, Yang}. Thus it is natural to ask what is the situation for Sprugnoli arrays. We shall see that the answer is perhaps more interesting: we find that the vertical half of a Sprugnoli array is a Sprugnoli array, while the horizontal half of a Sprugnoli array is in fact a Riordan array. Methods used in this paper include Lagrange--B\"urmann inversion \cite{Henrici, Merlini} and the diagonal method \cite{HK}.  Where sequences encountered in this paper have an entry in the On-Line Encyclopedia of Integer Sequences (OEIS) \cite{SL1, SL2}, we refer to them by their entry number.

In the next section, we review those results about Riordan and Sprugnoli arrays that are of relevance to this context.

\section{The Riordan group and the Sprugnoli group}
We let $$\mathcal{F}_r=\{ f(x) \in \mathbf{F}[[x]] | f(x)=a_r x^r+ a_{r+1}x^{r+1}+\cdots, a_r \ne 0\},$$ where $\mathbf{F}$ is a field of characteristic zero. A couple $(g, f) \in \mathcal{F}_0 \times \mathcal{F}_1$ defines a matrix $(a_{n,k})$ where
$$a_{n,k}=[x^n] g(x)f(x)^k.$$ Here, $[x^n]$ represents the linear functional that extracts the coefficient of $x^n$ of a power series \cite{How}. The set of such couples defines a group in the following manner.
\begin{itemize}
\item Identity: the identity element is $(1,x)$.
\item Product: the product in the group is given by $(g, f)\cdot (u,v)=(g\cdot u \circ f, v \circ f)$.
\item Inverse: the inverse of $(g, f)$ is given by $\left(\frac{1}{g \circ \bar{f}}, \bar{f}\right)$.
\end{itemize}
Here, $\bar{f}=f^{\langle -1 \rangle}$ is the compositional inverse of $f$. This exists because $f \in \mathcal{F}_1$.
We call the resulting group the Riordan group $\mathcal{R}$. Within this group, we have
$$(g, f)= (g,x) \cdot (1,f)$$ showing that in fact
$$\mathcal{R} = \mathcal{F}_0 \rtimes \mathcal{F}_1.$$

We recall the following result \cite{halfr}.
\begin{proposition} Given a Riordan array $M=(g,f)$, the vertical half $V$ of $M$ is the Riordan array
$$V=\left(\frac{x \phi'(x)g(\phi(x))}{\phi(x)}, \phi(x)\right),$$ where
$$\phi(x)=\Rev\left(\frac{x^2}{f(x)}\right).$$ The horizontal half $H$ of $M$ is the Riordan array
$$H=\left(\frac{x \phi'(x)g(\phi(x))}{\phi(x)}, f(\phi(x))\right).$$
\end{proposition}
We can also write
$$H=\left(\frac{\phi'}{h(\phi)},\phi\right)\cdot (g,f)=\left(\frac{x \phi'}{\phi},\phi\right)\cdot (g,f)=\left(\frac{\phi \phi' g(\phi)}{f(\phi)},f(\phi)\right),$$ where $f(x)=xh(x)$.
A Sprugnoli array is defined by a triple of power series $(g, f_1, f_2) \in \mathcal{F}_0 \times \mathcal{F}_1 \times \mathcal{F}_1$, where additionally $xf_2(x)$ is an even power series (only even powers of $x$ appear). A Sprugnoli array $(g,f_1, f_2)$ acts on a power series $h(x)$ as follows. We have
$$(g(x), f_1(x), f_2(x))\cdot h(x)= g(x) h_e(xf_2(x))+ g(x) f_1(x) h_o(xf_2(x)),$$ where
$$h_e(x)=\frac{h(\sqrt{x})+h(-\sqrt{x})}{2},$$
and
$$h_o(x)= \frac{h(\sqrt{x})-h(-\sqrt{x})}{2\sqrt{x}}$$ are the even and odd parts of $h(x)$.
To each Sprugnoli array $(g, f_1, f_2)$ we associate the matrix with general term $s_{n,k}$ given by
$$s_{n,k}=[x^n] g(x)f_1(x)^{k \bmod 2} (xf_2(x))^{\lfloor \frac{k}{2} \rfloor}.$$
In this matrix representation, the action of $(g,f_1, f_2)$ on $h(x)$ is equivalent to the matrix $(s_{n,k})$ multiplying the vector  $(h_0, h_1, h_2,\ldots)^T$ where the $h_i$ are the coefficients of $x^i$ in $h(x)$. We define the product of two Sprugnoli arrays by
$$(g, f_1, f_2)\cdot (u, v_1, v_2)=\left((g,f_1, f_2)\cdot u, \frac{(g,f_1,f_2)\cdot uv_1}{(g,f_1, f_2)\cdot u}, \frac{(g,f_1,f_2)\cdot uxv_2}{(g,f_1, f_2)\cdot u}\right).$$ With this product, the set of Sprugnoli arrays becomes a group, the \emph{Sprugnoli group} \cite{new}. In the matrix representation, the above product corresponds to matrix multiplication. The identity element of the group is $(1,x,x)$.

Sprugnoli arrays arise in several different contexts. The following \emph{horizontal merge} construct is one.
\begin{proposition} Let $A=(g_1, f)$ and $B=(g_2, f)$ where $f(x)$ is an odd power series. Define the array $C$ by
$$C_{n,k}=A_{n,k} \quad\text{if $n$ is even}, C_{n,k}=B_{n,k} \quad\text{if $n$ is odd}.$$
Then the matrix $(C_{n,k})$ is a Sprugnoli array.
\end{proposition}
\begin{proof} We have
$$C=(G, F_1, F_2)$$ where
\begin{align*}G(x)&=\frac{g_1(x)+g_1(-x)}{2}+\frac{g_2(x)-g_2(-x)}{2},\\
F_1(x)&=\frac{f(x)}{G(x)}\left(\frac{g_1(x)-g_1(-x)}{2}+\frac{g_2(x)+g_2(-x)}{2}\right),\\
F_2(x)&=\frac{1}{x}f(x)^2.\end{align*}
\end{proof}
We finish this section by noting that if $(t_{n,k})$ represents a lower-triangular matrix, then the matrix $(t_{n+k,k})$ with general $n,k$ element $t_{n+k,k}$ is called the \emph{rectification} of the lower-triangular matrix. This new matrix will then be a ``square'' matrix. Going in the opposite direction, if $M=(m_{n,k})$ represents a ``square'' matrix, then the matrix $(\tilde{m}_{n,k})=(m_{n-k,k})$, under the condition that $\tilde{m}_{n,k}=0$ if $k>n$, will be a lower-triangular matrix, called the \emph{depression} of $M$.

\section{The vertical half of a Sprugnoli array} In this section, we wish to study the vertical half $(t_{2n,n-k})$ of the Sprugnoli array $(g, f_1, f_2)$.
We let $f_2(x)=xh_2(x)$, where $h_2(x) \in \mathcal{F}_0$.
We have $$t_{2n-k,n}=[x^{2n-k}] g(x)f_1(x)^{k \bmod 2} (xf_2(x))^{\lfloor \frac{n}{2} \rfloor}.$$
If $n$ is even, we then have
\begin{align*}
t_{2n-k,n}&=[x^{2n-k}] g(x)(xf_2(x))^{\frac{n}{2}}\\
&=[x^{2n}] g(x)x^k x^{\frac{n}{2}}x^{\frac{n}{2}} h_2(x)^{\frac{n}{2}}\\
&=[x^n] g(x)x^k (\sqrt{h_2(x)})^n\\
&=[x^n] g(x) \frac{x^k}{\sqrt{h_2(x)}} (\sqrt{h_2(x)})^{n+1}\\
&=(n+1)[x^{n+1}] G_e\left(\Rev\left(\frac{x}{\sqrt{h_2(x)}}\right)\right),\quad \text{where $G_e'(x)=g(x) \frac{x^k}{\sqrt{h_2(x)}}$}\\
&=[x^n] \frac{d}{dx}G_e\left(\Rev\left(\frac{x}{\sqrt{h_2(x)}}\right)\right)\\
&=[x^n] G_e'\left(\Rev\left(\frac{x}{\sqrt{h_2(x)}}\right)\right) \frac{d}{dx} \left(\Rev\left(\frac{x}{\sqrt{h_2(x)}}\right)\right)\\
&=[x^n] \left(\frac{g(x)x^k}{\sqrt{h_2(x)}}\right)(\phi(x)) \phi'(x) \\
&=[x^n] \frac{g(\phi(x))\phi'(x)}{\sqrt{h_2(\phi(x))}}\phi(x)^k, \end{align*}
where $$\phi(x)=\Rev\left(\frac{x}{\sqrt{h_2(x)}}\right).$$
If $n$ is odd, then we have
\begin{align*}
t_{2n-k,n}&=[x^{2n-k}] g(x)f_1(x)(xf_2(x))^{\frac{n-1}{2}}\\
&=[x^n] g(x)\frac{f_1(x)x^k (\sqrt{h_2(x)})^n}{x \sqrt{h_2(x)}}\\
&=[x^n] g(x)\frac{f_1(x)x^k}{x h_2(x)} (\sqrt{h_2(x)})^{n+1}\\
&=(n+1) [x^{n+1}]G_o\left(\Rev\left(\frac{x}{\sqrt{h_2(x)}}\right)\right),\quad \text{where $G_o'(x)=g(x)\frac{f_1(x)x^k}{x h_2(x)}$}\\
&=[x^n] G_o'\left(\Rev\left(\frac{x}{\sqrt{h_2(x)}}\right)\right) \frac{d}{dx}\Rev\left(\frac{x}{\sqrt{h_2(x)}}\right)\\
&=[x^n] \left(\frac{g(x)f_1(x)x^k}{xh_2(x)}\right)(\phi(x)) \phi'(x)\\
&=[x^n] \frac{g(\phi(x))\phi'(x)f_1(\phi(x))}{f_2(\phi(x))} \phi(x)^k. \end{align*}
Thus we have
$$t_{2n-k,n}=[x^n]\text{if}\left(n \bmod 2=0, \frac{g(\phi(x))\phi'(x)}{\sqrt{h_2(\phi(x))}},\frac{g(\phi(x))\phi'(x)f_1(\phi(x))}{f_2(\phi(x))}\right) \phi(x)^k.$$ We are led to the following result.
\begin{proposition} Let $S$ be a Sprugnoli array $(g,f_1, f_2)$. Then the vertical half $(t_{2n,n-k})$ of the Sprugnoli array $S$ is a Sprugnoli array.
\end{proposition}
\begin{proof}
From the above, we see that the matrix  $(t_{2n,n-k})$ is the horizontal merging of the Riordan arrays
$$\left(\frac{g(\phi(x))\phi'(x)}{\sqrt{h_2(\phi(x))}}, \phi(x)\right), \left(\frac{g(\phi(x))\phi'(x)f_1(\phi(x))}{f_2(\phi(x))},\phi(x)\right),$$ and so is a Sprugnoli array.
\end{proof}

\section{The horizontal half of a Sprugnoli array}
We now look at the general term of the horizontal half $(t_{2n,n+k})$ of the Sprugnoli array $(g, f_1, f_2)$.  For this, we have
$$t_{2n,n+k} = [x^{2n}] g(x) f_1(x)^{k \bmod 2} (xf_2(x))^{\lfloor \frac{n+k}{2} \rfloor}.$$
If $n+k$ is even, we have
\begin{align*}
t_{2n,n+k}&=[x^{2n}] g(x)(xf_2(x))^{\frac{n+k}{2}}\\
&=[x^{2n}] g(x)x^{n+k} h_2(x)^{\frac{n+k}{2}}\\
&=[x^n] g(x)x^k (\sqrt{h_2(x)})^k (\sqrt{h_2(x)})^n\\
&=[x^n] g(x)\frac{(x \sqrt{h_2(x)})^k}{\sqrt{h_2(x)}} (\sqrt{h_2(x)})^{n+1}\\
&=(n+1) [x^{n+1}] G_1(\phi(x)) \quad \text{where $G_1'(x)=g(x)\frac{(x \sqrt{h_2(x)})^k}{\sqrt{h_2(x)}}$}\\
&=[x^n] G_1'(\phi(x))\phi'(x)\\
&=[x^n] g(\phi(x))\frac{(\phi(x) \sqrt{h_2(\phi(x))})^k}{\sqrt{h_2(\phi(x))}} \phi'(x)\\
&=[x^n] \frac{g(\phi(x))\phi'(x)}{\sqrt{h_2(\phi(x))}} (\phi(x) \sqrt{h_2(\phi(x))})^k\\
&=[x^n] \frac{g(\phi(x))\phi'(x)}{\sqrt{h_2(\phi(x))}} (\sqrt{xf_2}(\phi(x)))^k.
\end{align*}
If $n+k$ is odd, we have
\begin{align*}
t_{2n,n+k}&=[x^{2n}] g(x)f_1(x)(xf_2(x))^{\frac{n+k-1}{2}}\\
&=[x^{2n} g(x)f_1(x)x^{n+k-1} h_2(x)^{\frac{n+k-1}{2}}\\
&=[x^n] g(x)f_1(x)x^{k-1} (\sqrt{h_2(x)})^{k-1} (\sqrt{h_2(x)})^n\\
&=[x^n] g(x)f_1(x) \frac{(x \sqrt{h_2(x)})^k}{xh_2(x)} (\sqrt{h_2(x)})^{n+1}\\
&=(n+1) [x^{n+1}] G_2(\phi(x)) \quad \text{where $G_2'(x)= g(x)f_1(x) \frac{(x \sqrt{h_2(x)})^k}{xh_2(x)}$}\\
&=[x^n] G_2'(\phi(x)) \phi'(x)\\
&=[x^n] g(\phi(x))f_1(\phi(x)) \frac{(\phi(x) \sqrt{h_2(\phi(x))})^k}{\phi(x)h_2(\phi(x))} \phi'(x)\\
&=[x^n] \frac{g(\phi(x))f_1(\phi(x))\phi'(x)}{f_2(\phi(x))}  (\phi(x) \sqrt{h_2(\phi(x))})^k \\
&=[x^n] \frac{g(\phi(x))\phi'(x)f_1(\phi(x))}{f_2(\phi(x))} (\sqrt{xf_2}(\phi(x)))^k\\
&=[x^n] \frac{g(\phi(x))\phi'(x)f_1(\phi(x))}{f_2(\phi(x))} (\sqrt{\phi(x)f_2(\phi(x))})^k.
\end{align*}
Thus we have
$$t_{2n,n+k}=[x^n]\text{if}\left(n+k \bmod 2=0, \frac{g(\phi(x))\phi'(x)}{\sqrt{h_2(\phi(x))}},\frac{g(\phi(x))\phi'(x)f_1(\phi(x))}{f_2(\phi(x))}\right) (\sqrt{xf_2}(\phi(x)))^k.$$
We deduce that the generating function of the central sequence $t_{2n,n}$ is given by
$$\mathcal{G}(t_{2n,n})(x)=\text{if}\left(n \bmod 2=0, \frac{g(\phi(x))\phi'(x)}{\sqrt{h_2(\phi(x))}},\frac{g(\phi(x))\phi'(x)f_1(\phi(x))}{f_2(\phi(x))}\right).$$
We let $$g_1(x)=\frac{g(\phi(x))\phi'(x)}{\sqrt{h_2(\phi(x))}},$$ and
$$g_2(x)=\frac{g(\phi(x))\phi'(x)f_1(\phi(x))}{f_2(\phi(x))}.$$
Then we have
$$\mathcal{G}(t_{2n,n})(x)=\frac{g_1(x)+g_1(-x)}{2}+\frac{g_2(x)-g_2(-x)}{2}.$$ This gives us the following result.
\begin{proposition} The horizontal half of the Sprugnoli array $\left(g, f_1, f_2\right)$ is the Riordan array
$$\left(\mathcal{G}(t_{2n,n})(x), (\sqrt{\phi(x)f_2(\phi(x))})^k\right).$$
\end{proposition}
\begin{proof} We rectify the horizontal half to obtain the expression
\begin{align*}
t_{2(n+k),n+2k}&=[x^{n+k}]\text{if}\left(n+2k \bmod 2=0, \frac{g(\phi(x))\phi'(x)}{\sqrt{h_2(\phi(x))}},\frac{g(\phi(x))\phi'(x)f_1(\phi(x))}{f_2(\phi(x))}\right) (\sqrt{xf_2}(\phi(x)))^k\\
&=[x^{n+k}]\text{if}\left(n\bmod 2=0, \frac{g(\phi(x))\phi'(x)}{\sqrt{h_2(\phi(x))}},\frac{g(\phi(x))\phi'(x)f_1(\phi(x))}{f_2(\phi(x))}\right) (\sqrt{xf_2}(\phi(x)))^k\\
&=[x^{n+k}] \mathcal{G}(t_{2n,n})(x) (\sqrt{xf_2}(\phi(x)))^k.\end{align*}
Depressing the rectified array we get
$$t_{2n,n+k}=[x^n] \mathcal{G}(t_{2n,n})(x) (\sqrt{xf_2}(\phi(x)))^k.$$
\end{proof}
\begin{example}
We consider the Sprugnoli array
$$(g,f_1,f_2)=\left(\frac{1}{1-x}, \frac{x(1+x)}{1-x}, \frac{x}{1-x^2}\right).$$
Here, $h_2(x)=\frac{f_2(x)}{x}=\frac{1}{1-x^2}$. Hence $\phi(x)=\Rev\left(\frac{x}{\sqrt{h_2(x)}}\right)$ is obtained as follows.
We have $\frac{x}{\sqrt{h_2(x)}}=x \sqrt{1-x^2}$. To revert this, we solve the equation
$$u \sqrt{1-u^2}=x,$$
or $$u^2(1-u^2)=x^2.$$
We find that
$$\phi(x)=u(x)=\sqrt{\frac{1-\sqrt{1-4x^2}}{2}}=\frac{\sqrt{1+2x}-\sqrt{1-2x}}{2}.$$
Then
\begin{align*} g_1(x)&=\frac{g(\phi(x))\phi'(x)}{\sqrt{h_2(\phi(x))}}\\
&=\frac{1+\sqrt{1-4x^2}}{\sqrt{1-4x^2}(\sqrt{1-2x}-\sqrt{1+2x}+2)},\end{align*}
and
\begin{align*} g_2(x)&=\frac{g(\phi(x))\phi'(x)f_1(\phi(x))}{f2(\phi(x))}\\
&=\frac{(\sqrt{1+2x}+\sqrt{1-2x})(1+\sqrt{1-4x^2})(\sqrt{1+2x}-\sqrt{1-2x}+2)}{2\sqrt{1-4x^2}(\sqrt{1-2x}-\sqrt{1+2x}+2)^2}.\end{align*}
Then we find that
\begin{align*} \mathcal{G}(t_{2n,n})(x)&=\frac{g_1(x)+g_1(-x)}{2}+\frac{g_2(x)-g_2(-x)}{2}\\
&=\frac{(1+7x)\sqrt{1+2x}+(1-x)(1+2x)\sqrt{1-2x}}{(1+2x)\sqrt{1-2x}(1+\sqrt{1-4x^2})}\\
&=\frac{2+x-x^2-2\sqrt{1-4x^2}}{x\sqrt{1-4x^2}}.\end{align*}
Finally, we find that
$$\sqrt{\phi(x)f_2(\phi(x))} = x c(x^2)$$ where $c(x)=\frac{1-\sqrt{1-4x}}{2x}$ is the generating function of the Catalan numbers. Thus the horizontal half of the Sprugnoli array $\left(\frac{1}{1-x}, \frac{x(1+x)}{1-x}, \frac{x}{1-x^2}\right)$ is given by the Riordan array
$$\left(\frac{2+x-x^2-2\sqrt{1-4x^2}}{x\sqrt{1-4x^2}}, xc(x^2)\right).$$
\end{example}

\section{The diagonal method for Sprugnoli arrays}
The central sequence $t_{2n,n}$ of a Sprugnoli array corresponds to the diagonal of the corresponding rectified array. Thus we can use the diagonal method \cite{HK} to find its generating function. The bivariate generating function of the Sprugnoli array $(g, f_1, f_2)$ is given by
$$B(x,y)=\frac{g(x)(1+yf_1(x))}{1-y^2xf_2(x)}.$$
Sending $y \to y/x$ gives the generating function of the corresponding square matrix.
$$B(x,y/x)=\frac{g(x)(1+y/x f_1(x))}{1-y^2/x f_2(x)}.$$
We now use the transformation $y \to t/x$ (a shearing of axes so that the diagonal becomes the horizontal). We obtain
$$B(x, (t/x)/x)=\frac{g(x)(x^2+tf_1(x))}{x^3-f_2(x)t^2}.$$
The diagonal method now dictates that we find the roots (expressed in terms of $t$) of
$$x^3-f_2(x)t^2=0,$$ or equivalently
$$x^2-h_2(x)t^2=0.$$ We retain the ``small'' roots $r_i(t)$, that is, the roots that are elements of $\mathcal{F}_1$ (in $t$).
We also require the derivative of the denominator.
$$\frac{d}{dx} x^3-f_2(x)t^2=3x^2-f_2'(x)t^2.$$
The desired generating function (in $t$) is then given by
$$\sum_{i} \frac{g(r_i)(r_i^2+tf_1(r_i))}{3r_i^2-f_2'(r_i)t^2}.$$
\begin{example}
We wish to calculate the generating function of central sequence $t_{2n,n}$ of the Sprugnoli array
$$\left(g(x), f_1(x), f_2(x)\right)=\left(\frac{1}{1-x}, \frac{x(1+x)}{1-x}, \frac{x}{1-x^2}\right).$$
We have that
$$B(x, (t/x)/x)=\frac{\frac{x(t+(1+t)x-x^2}{(1-x)^2}}{x^3-\frac{t^2x}{1-x^2}}.$$
We then seek the small roots of
$$x^2-\frac{t^2}{1-x^2}.$$
We find that
$$r_1(t)=+\sqrt{\frac{1-\sqrt{1-4t^2}}{2}},$$ and
$$r_2(t)=-\sqrt{\frac{1-\sqrt{1-4t^2}}{2}}.$$
We also have
$$\frac{d}{dx} \left(x^3-\frac{t^2x}{1-x^2}\right)=3x^2-\frac{t^2(1+x^2)}{(1-x^2)^2}.$$
We find that the sought generating function is given by
\begin{align*}\mathcal{G}(t_{2n,n})(t)&=\sum_{i=1}^2 \frac{\frac{r_i(t+(1+t)r_i-r_i^2}{(1-r_i)^2}}{3r_i^2-\frac{t^2(1+r_i^2)}{(1-r_i^2)^2}}\\
&=\frac{2+t-t^2-2\sqrt{1-4t^2}}{t \sqrt{1-4t^2}}.\end{align*}
We now note that the second column in the vertical half $(t_{2n-k,n})$ is given by the sequence $t_{2n+1,n+1}$. This can be viewed as the central sequence of the array $(t_{n+1,k+1})$ which is the Sprugnoli array
$$\left(\frac{gf_1}{x}, \frac{xf_2}{f_1}, f_2\right)=\left(\frac{1+x}{(1-x)^2}, \frac{x}{(1+x)^2}, \frac{x}{1-x^2}\right).$$
Again using the diagonal method, we find that the generating function of the second column of the vertical half is given by
$$\mathcal{G}(t_{2n+1,n+1})(t)=\frac{4+t-6t^2-(4+t)\sqrt{1-4t^2}}{2t^2\sqrt{1-4t^2}}.$$ The ratio of the second column generating function and the first column generating function of the vertical half is then given by
$$\frac{\mathcal{G}(t_{2n+1,n+1})(t)}{\mathcal{G}(t_{2n,n})(t)}=\frac{4+t-16t^2-4t^3-(4+t-6t^2)\sqrt{1-4t^2}}{2t(\sqrt{1-4t^2}(t^2-t-2)-8t^2+2)}.$$ For this array, we have
$$\phi(t)=\sqrt{\frac{1-\sqrt{1-4t^2}}{2}}.$$
We conclude that the vertical half of $(g,f_1, f_2)$ is given by the Sprugnoli array
$$\left(\mathcal{G}(t_{2n,n})(t), \frac{\mathcal{G}(t_{2n+1,n+1})(t)}{\mathcal{G}(t_{2n,n})(t)}, \frac{1-\sqrt{1-4t^2}}{2}\right).$$
\end{example}

\section{A special example}
The Sprugnoli array $\left(\frac{1}{1-x}, \frac{x}{1+x}, \frac{x}{1-x^2}\right)$ \seqnum{A051159} begins
$$\begin{pmatrix}
1 & 0 & 0 & 0 & 0 & 0 & 0 \\
1 & 1 & 0 & 0 & 0 & 0 & 0 \\
1 & 0 & 1 & 0 & 0 & 0 & 0 \\
1 & 1 & 1 & 1 & 0 & 0 & 0 \\
1 & 0 & 2 & 0 & 1 & 0 & 0 \\
1 & 1 & 2 & 2 & 1 & 1 & 0 \\
1 & 0 & 3 & 0 & 3 & 0 & 1
\end{pmatrix}.$$
It is special because it is palindromic (``Pascal-like''), and because $g(x)f_1(x)=f_2(x)$. Its general $n,k$-th term is given by
$$t_{n,k}=\binom{n \bmod 2}{k \bmod 2 } \binom{\lfloor \frac{n}{2} \rfloor}{\lfloor \frac{k}{2} \rfloor}.$$ We see that its horizontal half is given by
\begin{align*}t_{2n,n+k}&=\binom{2n \bmod 2}{n+k \bmod 2 } \binom{\lfloor \frac{2n}{2} \rfloor}{\lfloor \frac{n+k}{2} \rfloor}\\
&=\binom{0}{n+k \bmod 2 } \binom{n}{\lfloor \frac{n+k}{2} \rfloor}\\
&=\frac{1+(-1)^{n-k}}{2} \binom{n}{\lfloor \frac{n+k}{2} \rfloor}.\end{align*}
This is the Riordan array
$$\left(\frac{1}{\sqrt{1-4x^2}}, \frac{1-\sqrt{1-4x^2}}{2x}\right),$$ which begins
$$\begin{pmatrix}
1 & 0 & 0 & 0 & 0 & 0 & 0 \\
0 & 1 & 0 & 0 & 0 & 0 & 0 \\
2 & 0 & 1 & 0 & 0 & 0 & 0 \\
0 & 3 & 0 & 1 & 0 & 0 & 0 \\
6 & 0 & 4 & 0 & 1 & 0 & 0 \\
0 & 10 & 0 & 5 & 0 & 1 & 0 \\
20 & 0 & 15 & 0 & 6 & 0 & 1
\end{pmatrix}.$$
In the OEIS, this is sequence \seqnum{A108044}. It appears as an example in \cite{SGWW}. Its inverse array is the coefficient array of the family of orthogonal polynomials $P_n(x)$ defined by $P_n(x)=0$ for $n<0$, $P_0(x)=1$, $P_1(x)=x$, $P_2(x)=x^2-2$, and
$$P_n(x)=xP_{n-1}(x)-P_{n-2}(x),\quad n>2.$$

The vertical half is given by
\begin{align*}
t_{2n-k,n}&=\binom{2n-k \bmod 2}{n \bmod 2 } \binom{\lfloor \frac{2n-k}{2} \rfloor}{\lfloor \frac{n}{2} \rfloor}\\
&=\binom{k}{n \bmod 2}\binom{\lfloor \frac{2n-k}{2} \rfloor}{\lfloor \frac{n}{2} \rfloor}.\end{align*}
This array begins
$$\begin{pmatrix}
1 & 0 & 0 & 0 & 0 & 0 & 0 \\
0 & 1 & 0 & 0 & 0 & 0 & 0 \\
2 & 1 & 1 & 0 & 0 & 0 & 0 \\
0 & 2 & 0 & 1 & 0 & 0 & 0 \\
6 & 3 & 3 & 1 & 1 & 0 & 0 \\
0 & 6 & 0 & 3 & 0 & 1 & 0 \\
20 & 10 & 10 & 4 & 4 & 1 & 1
\end{pmatrix}.$$
This is the Sprugnoli array
$$\left(\frac{1}{1-4x^2}, x(1+xc(x^2)), xc(x^2)\right),$$
where $c(x)=\frac{1-\sqrt{1-4x}}{2x}$ is the generating function of the Catalan numbers. Taking this array modulo $2$, gives row sums that we conjecture are the sequence \seqnum{A080100}, in which the $n$-th term $a_n$ is
$$a_n=2^{\text{number of}\,0's\,\text{in the binary representation of}\,n}.$$
It is interesting to note that the lower-triangular matrix with $n,k$-th term $\binom{k}{n \bmod 2}$, which begins
$$\begin{pmatrix}
1 & 0 & 0 & 0 & 0 & 0 & 0 & 0 \\
0 & 1 & 0 & 0 & 0 & 0 & 0 & 0 \\
1 & 1 & 1 & 0 & 0 & 0 & 0 & 0 \\
0 & 1 & 0 & 1 & 0 & 0 & 0 & 0 \\
1 & 1 & 1 & 1 & 1 & 0 & 0 & 0 \\
0 & 1 & 0 & 1 & 0 & 1 & 0 & 0 \\
1 & 1 & 1 & 1 & 1 & 1 & 1 & 0 \\
0 & 1 & 0 & 1 & 0 & 1 & 0 & 1
\end{pmatrix},$$ is the Sprugnoli array
$$\left(\frac{1}{1-x^2}, x(1+x), x\right).$$ Its row sums are sequence \seqnum{A026741} which begins
$$1, 1, 3, 2, 5, 3, 7, 4, 9, 5, 11],\ldots.$$ This sequence interleaves odd numbers with the natural numbers.
The inverse of this matrix begins
$$\begin{pmatrix}
1 & 0 & 0 & 0 & 0 & 0 & 0 & 0 \\
0 & 1 & 0 & 0 & 0 & 0 & 0 & 0 \\
-1 & -1 & 1 & 0 & 0 & 0 & 0 & 0 \\
0 & -1 & 0 & 1 & 0 & 0 & 0 & 0 \\
0 & 1 & -1 & -1 & 1 & 0 & 0 & 0 \\
0 & 0 & 0 & -1 & 0 & 1 & 0 & 0 \\
0 & 0 & 0 & 1 & -1 & -1 & 1 & 0 \\
0 & 0 & 0 & 0 & 0 & -1 & 0 & 1
\end{pmatrix}.$$ When we act on the Fibonacci numbers $0,1,1,2,3,5,\ldots$ with this matrix we get a ``pair-reversal'' version of the Fibonacci numbers
$$0, 1, 0, 1, 1, 3, 2, 8, 5, 21, 13,\ldots.$$

\section{Sequence discovery with matrix halves}
We have seen in the last section that interesting sequences, often row sums, can emerge by studying the halves of basic arrays. We give further examples in this section. For this, we consider the sequence \seqnum{A107249}, which is the lower-triangular array with general term
$$t_{n,k}=\binom{\lfloor \frac{2n-k-2}{2} \rfloor}{\lfloor \frac{n-k}{2} \rfloor}.$$ This array begins
$$\begin{pmatrix}
1 & 0 & 0 & 0 & 0 & 0 & 0 & 0 \\
1 & 1 & 0 & 0 & 0 & 0 & 0 & 0 \\
1 & 1 & 1 & 0 & 0 & 0 & 0 & 0 \\
2 & 1 & 1 & 1 & 0 & 0 & 0 & 0 \\
3 & 2 & 2 & 1 & 1 & 0 & 0 & 0 \\
6 & 3 & 3 & 2 & 1 & 1 & 0 & 0 \\
10 & 6 & 6 & 3 & 3 & 1 & 1 & 0 \\
20 & 10 & 10 & 6 & 4 & 3 & 1 & 1
\end{pmatrix}.$$
The first column of this matrix is given by
$$a_n=\binom{n-1}{\lfloor \frac{n}{2} \rfloor}.$$  We then have
$$a_{2n}=\binom{2n-1}{n},\quad a_{2n-1}=\binom{2n}{n}.$$ We deduce that the generating function of the first column is
$$\frac{1}{2}\left(1+\frac{1}{\sqrt{1-4x^2}}\right)+\frac{x}{\sqrt{1-4x^2}}=\frac{1+2x+\sqrt{1-4x^2}}{2\sqrt{1-4x^2}}.$$
We note that the Hankel transform \cite{Hankel} of the sequence $a_n$ is the sequence $1,0,-1,0,1,0,-1,0,\ldots$, while that of $a_{n+1}$ is the all $1$'s sequence, and that of $a_{n+2}$ is $(-1)^{\binom{n+1}{2}}$. The array $(t_{n,k})$ is the Sprugnoli array
$$\left(\frac{1+2x+\sqrt{1-4x^2}}{2\sqrt{1-4x^2}}, x, xc(x^2)\right).$$ The inverse of this array is the Sprugnoli array
$$\left(\frac{1-x-x^2}{1-x^2}, \frac{x(1-x)(1-x^2)}{1-x-x^2}, x(1-x^2)\right).$$
The horizontal half $H$ of $(t_{n,k})$ is given by the array with general $n,k$ term
$$\binom{\lfloor \frac{3n-k-2}{2} \rfloor}{\lfloor \frac{n-k}{2}\rfloor}.$$
This array begins
$$\begin{pmatrix}
1 & 0 & 0 & 0 & 0 & 0 & 0 & 0 \\
1 & 1 & 0 & 0 & 0 & 0 & 0 & 0 \\
2 & 1 & 1 & 0 & 0 & 0 & 0 & 0 \\
3 & 3 & 1 & 1 & 0 & 0 & 0 & 0 \\
10 & 4 & 4 & 1 & 1 & 0 & 0 & 0 \\
15 & 15 & 5 & 5 & 1 & 1 & 0 & 0 \\
56 & 21 & 21 & 6 & 6 & 1 & 1 & 0 \\
84 & 84 & 28 & 28 & 7 & 7 & 1 & 1
\end{pmatrix}.$$
This is the Riordan array
\begin{scriptsize}
$$\left(\frac{x\left(4 \sin\left(\frac{2}{3}\sin^{-1}\left(\frac{3\sqrt{3}x}{2}\right)\right)-\sqrt{3}\left(6x\cos\left(\frac{1}{3}\sin^{-1}\left(\frac{3\sqrt{3}x}{2}\right)\right)+\sqrt{4-27x^2}\right)\right)}{\sqrt{4-27x^2}\left(4 \sin\left(\frac{1}{3}\sin^{-1}\left(\frac{3\sqrt{3}x}{2}\right)\right)-3\sqrt{3}\right)x},\frac{2}{\sqrt{3}}\sin\left(\frac{1}{3}\sin^{-1}\left(\frac{\sqrt{27}x}{2}\right)\right)\right),$$
\end{scriptsize}
where the second term is $xt(x^2)$ with $t(x)$ the generating function of the ternary numbers $\frac{1}{2n+1}\binom{3n}{n}$ \seqnum{A001764}. The inverse of this array is given by the Riordan array
$$\left(\frac{1-3x^2}{1+x-x^2-x^3}, x(1-x^2)\right).$$
The vertical half $V$ of $(t_{n,k})$ is given by the matrix with general term $\binom{\lfloor \frac{3n-2k-2}{2} \rfloor}{\lfloor \frac{n-k}{2} \rfloor}$. This array begins
$$\begin{pmatrix}
1 & 0 & 0 & 0 & 0 & 0 & 0 & 0 \\
1 & 1 & 0 & 0 & 0 & 0 & 0 & 0 \\
2 & 1 & 1 & 0 & 0 & 0 & 0 & 0 \\
3 & 2 & 1 & 1 & 0 & 0 & 0 & 0 \\
10 & 4 & 3 & 1 & 1 & 0 & 0 & 0 \\
15 & 10 & 4 & 3 & 1 & 1 & 0 & 0 \\
56 & 21 & 15 & 5 & 4 & 1 & 1 & 0 \\
84 & 56 & 21 & 15 & 5 & 4 & 1 & 1
\end{pmatrix}.$$
The inverse array begins
$$\begin{pmatrix}
1 & 0 & 0 & 0 & 0 & 0 & 0 & 0 \\
-1 & 1 & 0 & 0 & 0 & 0 & 0 & 0 \\
-1 & -1 & 1 & 0 & 0 & 0 & 0 & 0 \\
0 & -1 & -1 & 1 & 0 & 0 & 0 & 0 \\
-3 & 0 & -2 & -1 & 1 & 0 & 0 & 0 \\
2 & -3 & 1 & -2 & -1 & 1 & 0 & 0 \\
-10 & 2 & -3 & 1 & -3 & -1 & 1 & 0 \\
10 & -10 & 3 & -3 & 2 & -3 & -1 & 1
\end{pmatrix}.$$ This array is more easily tractable. We find that it is equal to the Sprugnoli array
$$\left(\frac{\sqrt{1-4x^2}(x+(x-2)\sqrt{1+4x^2})+2(1-3x^2)\sqrt{1+4x^2}}{2x\sqrt{1-4x^2}\sqrt{1+4x^2}},x,x(1-x^2c(x^2))\right).$$
The sequence $b_n$ with generating function $\frac{\sqrt{1-4x^2}(x+(x-2)\sqrt{1+4x^2})+2(1-3x^2)\sqrt{1+4x^2}}{2x\sqrt{1-4x^2}\sqrt{1+4x^2}}$ begins $$ 1, -1, -1, 0, -3, 2, -10, 10, -35, 42, -126, 168, -462, \ldots.$$ The Hankel transform of this sequence has the generating function
$$\frac{(1-2x)(1+8x^2)}{1+x^2+16x^4}.$$ The Hankel transform of the sequence $-b_{n+1}$ has the generating function
$$\frac{1-4x}{1-3x+4x^2},$$ while the Hankel transform of the sequence $-b_{n+2}$ has the generating function
$$\frac{1+3x-16x^3}{1+x^2+16x^4}.$$
We note that the Hankel transform of the expansion of $1-x^2c(x^2)$ is the sequence that begins
$$1, -1, 2, -2, 3, -3, 4, -4, 5, -5,\ldots.$$
The matrix product $V^{-1}H$ yields an array that begins
$$\begin{pmatrix}
1 & 0 & 0 & 0 & 0 & 0 & 0 & 0 \\
0 & 1 & 0 & 0 & 0 & 0 & 0 & 0 \\
0 & 0 & 1 & 0 & 0 & 0 & 0 & 0 \\
0 & 1 & 0 & 1 & 0 & 0 & 0 & 0 \\
0 & -1 & 1 & 0 & 1 & 0 & 0 & 0 \\
0 & 3 & 0 & 2 & 0 & 1 & 0 & 0 \\
0 & -4 & 2 & -1 & 2 & 0 & 1 & 0 \\
0 & 10 & 0 & 6 & 0 & 3 & 0 & 1
\end{pmatrix}.$$
The second column of this array has generating function
$$\frac{(1+x)(1+2x-\sqrt{1-4x^2}}{2(1+2x)},$$ while the third column is given by $x^2c(x^2)$. Thus we have
$$V^{-1}H=\left(1, \frac{(1+x)(1+2x-\sqrt{1-4x^2})}{2(1+2x)},xc(x^2)\right).$$
We note that the sequence $1,0,1,-1,3,-4,10,\ldots$ is given by $(-1)^n \binom{n-1}{\lfloor \frac{n-2}{2} \rfloor}$, and that its Hankel transform is the periodic sequence
$$1, 1, 1, 0, 0, -1, -1, -1, -1, 0, 0, 1, 1, 1, 1, 0, 0, -1, -1, -1, -1,\ldots.$$

\section{The vertical and horizontal $p$-th arrays}
Given a lower-triangular matrix $(t_{n,k})$, we shall call the vertical $p$-th array the matrix with general term $(t_{pn-k,(p-1)n})$ and we shall call the horizontal $p$-th array the matrix with general term $(t_{pn, (n-1)n+k})$. Thus the vertical and horizontal halves correspond to $p=2$, while the original matrix is given by $p=1$. It is shown in \cite{He} that the vertical and horizontal $p$-th arrays of a Riordan array are again Riordan arrays. To motivate the following discussion, we give examples of specific $p$-th arrays.
\begin{example} 
We consider sequence \seqnum{A051159} in the On-Line Encyclopedia of Integer Sequences (OEIS)  which is the Sprugnoli array
$$\left(\frac{1}{1-x}, \frac{x}{1+x}, \frac{x}{1-x^2}\right).$$ This has general term $t_{n,k}$ where
$$t_{n,k} =\binom{n \bmod 2}{k \bmod 2}\binom{\lfloor \frac{n}{2} \rfloor}{\lfloor \frac{k}{2} \rfloor}.$$
For the vertical $p$-th arrays, we have
\begin{align*}
(t_{2n-k,n})&=\left(\frac{1}{\sqrt{1-4x^2}}, x(1+xc(x)), xc(x^2)\right)\quad&\text{Sprugnoli}\\
(t_{3n-k,2n})&=\left(\frac{1-3x^2}{1+x}, x(1-x^2)\right)^{-1}\quad&\text{Riordan}\\
(t_{4n-k,3n})&=\left(1-4x^2, x(1+x)(1-x)^2,x(1-x^2)^3\right)^{-1}\quad&\text{Sprugnoli}\\
(t_{5n-k,4n})&=\left(\frac{1-5x^2}{1+x}, x(1-x^2)^2\right)^{-1}\quad&\text{Riordan}\\
(t_{6n-k,5n})&=\left(1-6x^2,x(1+x)^2(1-x)^3,x(1-x^2)^5\right)^{-1}\quad&\text{Sprugnoli}\\
(t_{7n-k,6n})&=\left(\frac{1-7x^2}{1+x}, x(1-x^2)^3\right)^{-1}\quad&\text{Riordan}\\
(t_{8n-k,7n})&=\left(1-8x^2, x(1+x)^3(1-x)^4, x(1-x^2)^7\right)^{-1}\quad&\text{Sprugnoli}
\end{align*}
\end{example}
\begin{example}
We take the example of \seqnum{A051159} again, and look at the horizontal $p$-th arrays of this Sprugnoli array.
We have
\begin{align*}
(t_{2n,n+k})&=\left(\frac{1}{\sqrt{1-4x^2}}, xc(x^2)\right)\quad&\text{Riordan}\\
(t_{3n,2n+k})&=\left(\frac{(1-x)(1-2x^2)}{1+x^2}, \frac{x(1+x)}{1-x^4}, \frac{x}{(1+x^2)^3}\right)^{-1}\quad&\text{Sprugnoli}\\
(t_{4n,3n+k})&=\left(\frac{1-3x^2}{1+x^2}, \frac{x}{(1+x^2)^2}\right)^{-1}\quad&\text{Riordan}\\
(t_{5n,4n+k})&=\left(\frac{(1-x)(1-4x^2)}{1+x^2}, \frac{x}{(1-x)(1+x^2)^2}, \frac{x}{(1+x^2)^5}\right)^{-1}\quad&\text{Sprugnoli}\\
(t_{6n,5n+k})&=\left(\frac{1-5x^2}{1+x^2}, \frac{x}{(1+x^2)^3}\right)^{-1}\quad&\text{Riordan}\\
(t_{7n,6n+k})&=\left(\frac{(1-x)(1-6x^2)}{1+x^2}, \frac{x(1+x)}{(1+x^2)(1+x^2)^3},\frac{x}{(1+x^2)^7}\right)^{-1}\quad&\text{Sprugnoli}\\
(t_{8n,7n+k})&=\left(\frac{1-7x^2}{1+x^2}, \frac{x}{(1+x^2)^4}\right)^{-1}\quad&\text{Riordan}.\end{align*}
\end{example}
We note that the Riordan arrays encountered actually lie in the intersection of the Riordan group and the Sprugnoli group. It is appropriate to call them Riordan-Sprugnoli arrays.

\section{The vertical $p$-th arrays}
This leads us to the following results, for which we will need to the following lemma.
\begin{lemma} \label{vert}
Let $C(z) \in \mathcal{F}_0$, and let 
$$\psi(x)=\Rev\left(\frac{x}{C(x)}\right),\qquad J(z)=\frac{z\psi'(z)}{\psi(z)}.$$
For $F \in \mathbf{F}[[z]]$ and integers $m,r\ge 0$, we have 
\begin{equation}[z^m]J(z)F(\psi(z))\psi(z)^r=[u^{m-r}]F(u)C(u)^m. \tag{1}\end{equation}
\end{lemma}
\begin{proof} We let $z=\frac{u}{C(u)}$, so $\psi(z)=u$. 
Then $\ln(u)=\ln(\psi(z)) \Longrightarrow \frac{du}{u}=\frac{\psi'(z)}{\psi(z)}dz=J(z)\frac{dz}{z}$. 
We then have 
\begin{align*} u^r F(u)C(u)^m u^{-m-1}du&=u^rF(u)\left(\frac{C(u)}{u}\right)^m\frac{du}{u}\\
&=\psi(z)^r F(\psi(z)) z^{-m} J(z) \frac{dz}{z}\\
&=J(z)F(\psi(z))\frac{1}\psi(z)^r {z^{m+1}}dz.\end{align*}
The result now follows from
$$\Res_u u^r F(u)C(u)^m \frac{du}{u^{m+1}}=\Res_z J(z)F(\psi(z))\psi(z)^r \frac{dz}{z^{m+1}}.$$
\end{proof}
\begin{proposition} Given a Sprugnoli array $(t_{n,k})$, the vertical $2p$-th arrays $(t_{2pn-k, (2p-1)n})$ are Sprugnoli arrays.
\end{proposition}
\begin{proof}
We write $f_1(x)=xa(x)$, $f_2(x)=xb(x^2)$, where $g(0)a(0)b(0)\ne 0$. We have 
$$t_{n,k}=[x^{n-k}] g(x)a(x)^{\rho}b(x^2)^{(k-\rho)/2}, \qquad \rho=k \bmod 2.$$
For $p\ge1$, let 
$$C(z)=b(z)^{2p-1},\quad \psi=\Rev(z/C(z)), \quad J=z\psi'/\psi,$$ 
and $$h(x)=g(x)a(x)b(x^2)^{p-1}.$$
Let $E$ be the sought $2p$-th vertical array. We have
\begin{align*}E_{n,k}&=[x^{(2pn-k)-(2p-1)n}] g(x)a(x)^{\rho}b(x^2)^{\frac{(2p-1)n-\rho}{2}}\\
&=[x^{n-k}] g(x)a(x)^{\rho}b(x^2)^{\frac{(2p-1)n-\rho}{2}}.\end{align*}
We have 
$$E_{2m,k}=[x^{2m-k}]g(x)b(x^2)^{(2p-1)m},$$
$$E_{2m+1,k}=[x^{2m+1-k}] h(x)b(x^2)^{(2p-1)m}.$$
Separating by parity of $k$, this gives us the four identities, where we have used (1).
\begin{align*}E_{2m, 2\ell}&=[z^{m-\ell}]g_e(z)C(z)^m=[x^{2m}]J(x^2)g_e(\psi(x^2))\psi(x^2)^{\ell},\\
E_{2m+1,2\ell}&=[z^{m-\ell}] h_o(z)C(z)^m=[x^{2m}]J(x^2)h_o(\psi(x^2))\psi(x^2)^{\ell},\\
E_{2m, 2\ell+1}&=[z^{m-\ell-1}]g_o(z)C(z)^m=[x^{2m}]J(x^2)g_o(\psi(x^2))\psi(x^2)^{\ell+1},\\
E_{2m+1,2\ell+1}&=[z^{m-\ell}] h_e(z)C(z)^m=[x^{2m}]J(x^2)h_e(\psi(x^2))\psi(x^2)^{\ell+1}.\end{align*}
We then have
$$\sum_{n \ge 0} E_{n,2\ell}x^n=(J(x^2)(g_e(\psi(x^2))+xh_o(\psi(x^2))))\psi(x^2)^{\ell},$$ and
$$ \sum_{n \ge 0} E_{n,2\ell+1}x^n=(J(x^2)(\psi(x^2)g_o(\psi(x^2))+xh_e(\psi(x^2))))\psi(x^2)^{\ell}.$$ We let
$$U(x)=J(x^2)(g_e(\psi(x^2))+xh_o(\psi(x^2)))$$ and
$$W(x)=J(x^2)(\psi(x^2)g_o(\psi(x^2))+xh_e(\psi(x^2))).$$ These are the generating functions of the first and second column of the vertical $2p$-th array $E$. We then have
$$E=\left(U(x), \frac{W(x)}{U(x)}, \frac{\psi(x^2)}{x}\right).$$
We have $U(0)=g(0)$, so $U \in \mathcal{F}_0$. We have $[x]\frac{W}{U}=a(0)b(0)^{p-1}$, so $\frac{W}{U} \in \mathcal{F}_1$, and $\frac{\psi(x^2)}{x}$ is odd. Thus $E$ is a Sprugnoli array.
 \end{proof}
\begin{proposition} Given a Sprugnoli array $(t_{n,k})$,  the vertical $(2p+1)$-th arrays $t_{(2p-1)n-k,(2p-2)n})$ are Riordan arrays.\end{proposition}
\begin{proof}
We have 
$$t_{n,k}=[x^{n-k}] g(x)a(x)^{\rho}b(x^2)^{(k-\rho)/2}, \qquad \rho=k \bmod 2.$$
The original column $(2p-2)n$ is always even. Thus if $O$ is the array sought, we have 
$$O_{n,k}=[x^{n-k}] g(x)b(x^2)^{(p-1)n}=[x^{n-k}]g(x)v(x)^n,$$ where 
$$v(x)=b(x^2)^{p-1}.$$ 
We now apply (10), with $C=v$, $\psi=\phi$, $F=g$ and $r=k$. It follows that 
$$O_{n,k}=[x^n] \frac{x\phi'(x)}{\phi(x)}g(\phi(x))\phi(x)^k.$$ 
Thus we have 
$$O=\left(\frac{x\phi'(x)}{\phi(x)}g(\phi(x)), \phi(x)\right).$$
The first component has constant term $g(0)\ne 0$, so is in $\mathcal{F}_0$, and we have $\phi'(0)=b(0)^{p-1}\ne 0$, so $\phi(x)\in \mathcal{F}_1$.
\end{proof}

\section{The horizontal $p$-th arrays}
\begin{proposition} Let $S=(t_{n,k})$ be a Sprugnoli array. Then the horizontal $2p$-th arrays of $S$ are Riordan arrays.
\end{proposition}
\begin{proof}
We have seen that the horizontal half $(t_{2n,n+k})$ of $S$ is a Riordan array. Let $T_{n,k}=t_{2n,n+k}$. Then the horizontal half of the matrix $(T_{n,k})$ has general term
$$T_{2n,n+k}=t_{2(2n), 2n+(n+k)}=t_{4n,3n+k}.$$ Since the matrix $(T_{n,k})$ is a Riordan array, so is the array $(t_{4n,3n+k})$. Iterating this process shows that all arrays $(t_{2pn, (2p-1)n+k})$ are Riordan arrays.
\end{proof}
In order to investigate the horizontal $(2p+1)$-th arrays, we will need the following result.
\begin{lemma}\label{horiz} Let $U(z) \in \mathcal{F}_0$, and let $\phi(z)=\Rev\left(\frac{z}{U(z)}\right)$. If $H \in \mathbf{F}[[z]]$, and $n\ge0$, we have
\begin{equation}[x^n] \frac{x\phi'(x)}{\phi(x)}H(\phi(x))=[z^n]H(z)U(z)^n. \tag{2}\end{equation}
\end{lemma}
\begin{proof} We let $x=\frac{z}{U(z)}$. Then $z=\phi(x)$ and $dz=\phi'(x)dx$. We have
\begin{align*}
H(z)U(z)^n\frac{1}{z^{n+1}}dz&=H(\phi(x))U(\phi(x))^n\frac{1}{\phi(x)^{n+1}}\phi'(x)dx\\
&=H(\phi(x))\frac{\phi(x)^n}{x^n}\frac{1}{\phi(x)^{n+1}}\phi'(x)dx\\
&=H(\phi(x))\frac{\phi'(x)}{\phi(x)}x^{-n}dx.\end{align*}
Thus we have
$$\Res_x H(\phi(x))\frac{\phi'(x)}{\phi(x)}x^{-n}dx=Res_z H(z)U(z)^n z^{-n-1}dz,$$ or
$$\Res_x H(\phi(x))\frac{x\phi'(x)}{\phi(x)}x^{-n-1}dx=Res_z H(z)U(z)^n z^{-n-1}dz.$$
The result follows from this.
\end{proof}
\begin{proposition}  Given a Sprugnoli array $(t_{n,k})$, the horizontal $(2p+1)$-th arrays $(t_{(2p+1)n,2pn+k})$ are Sprugnoli arrays.
\end{proposition}
\begin{proof}
We let $\psi(x)=\frac{x}{h_2(x)^p}$, $\phi(x)=\Rev(\psi(x))$, and $J(x)=\frac{x \phi'(x)}{\phi(x)}$. We have $\phi(x)=xh_2(\phi)^p$. The power series $J\in \mathcal{F}_0$ has constant term $1$. We claim that the horizontal $(2p+1)$-th array is the Sprugnoli array
$$S=\left(J(x)g(\phi(x)), f_1(\phi(x)), \frac{\phi(x)f_2(\phi(x))}{x}\right).$$ 
We let $k=2m+\rho$, where $\rho=0\,\text{or}\,1$. Then 
\begin{align*}S_{n,2m+\rho}&=[z^{(2p+1)n}]g(z)f_1(z)^{\rho}(zf_2(z))^{pn+m}\\
&=[z^{(2p+1)n}]g(z)f_1(z)^{\rho}(z^2h_2(z))^{pn+m}\\
&=[z^{(2p+1)n}] g(z)f_1(z)^{\rho}z^{2pn}(zf_2(z))^m h_2(z)^{pn}\\
&=[z^n] g(z)f_1(z)^{\rho}(zf_2(z))^m h_2(z)^{pn}\\
&=[x^n] J(x)g(\phi(x))f_1(\phi(x))^{\rho}((xf_2)(\phi(x)))^m\qquad \text{using (2)}\\
&=[x^n] J(x)g(\phi(x))f_1(\phi(x))^{\rho}(\phi(x)f_2(\phi(x)))^m.\\
&=[x^n] J(x)g(\phi(x))f_1(\phi(x))^{\rho}(x\frac{\phi(x)f_2(\phi(x))}{x})^m
\end{align*}
Thus $S$ has the desired form and is a Sprugnoli array.
\end{proof}

\section{Conclusion} The structural properties of Sprugnoli arrays is an area of current research. In this paper, we have shown that the horizontal half of a Sprugnoli array is a Riordan array, while the vertical half of a Sprugnoli array is a Sprugnoli array. Moreover, we  have shown that the vertical and horizontal $p$-arrays alternate respectively between being Riordan and Sprugnoli, and Sprugnoli and Riordan. This points to a richer internal structure than is the case for Riordan arrays. The methods of Lagrange--B\"urmann inversion and the diagonal method have proven effective in this study.  Some significant examples have been presented, and we show how studying the halves of selected Sprugnoli arrays can lead to sequences with interesting properties. As with Riordan arrays, areas of application of Sprugnoli arrays include combinatorial identities, lattice paths, and orthogonal polynomials \cite{OPS}. The role of Sprugnoli arrays and their halves in these and other areas is an active area of research.

\section{Declaration} The author is the sole author of this work. No funding was required for this work. The author declares no conflicts of interest. A generative AI (Academia Co-Scientist) was used to identify the content of Lemmas (\ref{vert}) and (\ref{horiz}) which were adapted by the author for the purpose of proving the author's conjecture concerning the structure of the $p$-th arrays.

\bigskip
\hrule
\bigskip
\noindent 2020 {\it Mathematics Subject Classification}:
Primary 15B36; Secondary 05A15, 11B83, 15A30, 20H25.
﻿
\noindent \emph{Keywords:} Riordan array, Sprugnoli array, vertical half, horizontal half.
﻿
﻿
﻿

﻿
﻿
\end{document}